\documentclass[11pt]{article}
\usepackage[T1]{fontenc}
\usepackage{amsmath,amsfonts,amssymb,amsthm}
\usepackage{CormorantGaramond}
\usepackage[a4paper,margin=25mm,top=22mm,bottom=24mm]{geometry}
\usepackage[colorlinks=true,linkcolor=black,citecolor=black,urlcolor=blue,pdftitle={Beyond Cohn--Elkies},pdfauthor={Nina Zubrilina}]{hyperref}

\newtheorem{theorem}{Theorem}
\newtheorem{proposition}[theorem]{Proposition}
\newtheorem{lemma}[theorem]{Lemma}

\newcommand{\R}{\mathbb R}
\newcommand{\E}{\mathbb E}
\newcommand{\eps}{\varepsilon}
\newcommand{\vol}{\operatorname{vol}}
\newcommand{\ang}[1]{\langle #1\rangle}
\renewcommand{\Re}{\operatorname{Re}}
\renewcommand{\Im}{\operatorname{Im}}
\newcommand{\dd}{\,d}
\newcommand{\CE}{\mathrm{CE}}
\begin{document}
\begin{center}
{\Large\scshape Beyond Cohn--Elkies\par}
\medskip
{\large Nina Zubrilina\par}
\end{center}

\begin{abstract}
We give an exponential improvement to the Cohn--Elkies upper bound on sphere packing densities in high dimensions.
\end{abstract}

\section*{Introduction}
Let $\Delta_n$ be the supremum of upper densities of packings of equal balls in $\R^n$. The Cohn--Elkies bound \cite{CE} gives
\[
 \Delta_n\le\CE_n,\qquad
 \CE_n:=\frac{v_n}{2^n}\inf_f\frac{f(0)}{\widehat f(0)},\qquad
 \widehat f(\xi):=\int_{\R^n}f(x)e^{-2\pi i\ang{x,\xi}}\dd x, 
\]
where the infimum is taken over real Schwartz functions with $\widehat f(0)>0$, $\widehat f\ge0$ and $f(x)\le0$ for $|x|\ge1$, and $v_n$ denotes the volume of the unit ball. In particular, by \cite[Ch.~1, Thm.~1.1]{O},
\[
 \limsup_{n\to\infty}\Delta_n^{1/n}
 \le \lim_{n\to\infty}\CE_n^{1/n}
 =\sqrt{\frac{e}{2\pi}}=:\sigma\approx 0.6577446235.
\]

\begin{theorem}\label{main}
There is an absolute constant $\eps>0$\footnote{Here we prove the existence of $\eps$. Refining the argument gives $\eps\approx 1.41415\cdot10^{-11}$ \cite{four}. Lean formalizations of parts of the proof are available on \href{https://github.com/AstroNinja389/cohn-elkies-plus}{GitHub}.} such that
\[
 \limsup_{n\to\infty}\Delta_n^{1/n}\le \sigma-\eps.
\]
\end{theorem}
\noindent\textbf{Outline of the proof.} The main idea is to relax the sign condition on the Cohn--Elkies auxiliary function $f$.  It suffices to look at periodic packings; let $\Lambda$ be a period lattice and write the set of centers as a disjoint union $\mathcal P:=\bigcup_{j=1}^N(x_j+\Lambda)$. Define
\begin{equation}\label{theta}
 \Theta_{\mathcal P}(z)
:=\frac1N\sum_{j=1}^N\sum_{y\in\mathcal P}
  e^{-\pi z|x_j-y|^2},\qquad \Re z>0.
\end{equation}

\begin{enumerate}
\item We construct an auxiliary function $F$ and express the sum of $F(x-y)$ over pairs of distinct centers in terms of $\Theta_{\mathcal P}(z)-1$. In \S\ref{analytic} we prove that sufficient cancellation in $\Theta$ allows us to bound this sum without imposing the pointwise sign condition on $F$. This gives $\Delta_n\le e^{-cn}\CE_n$ for some $c>0$.

\item In \S\ref{geom} we prove this phase cancellation. If it fails, we find a point $w$ and a set $S$ of packing centers at nearly the same distance from $w$ such that cancellation still fails for pairs in $S$. We translate the packing so that $w=0$. For $x\in S$, we compare the phases of $(x,y)$ and $(x,y')$ as $y,y'$ vary over $S$. Then
\[
 |x-y|^2-|x-y'|^2
 =|y|^2-|y'|^2-2\ang{x,y-y'},
\]
and only the last term depends on $x$. Average over $x\in S$; taking higher moments and applying Plancherel's theorem, we deduce that for some even $k$, many pairs of distinct $k$-tuples $(y_1,\ldots,y_k)$ in $S^k$ give nearly equal values of
\[
 \sum_{j=1}^{k/2}(y_j-y_{j+k/2}).
\]

\item In \S\S\ref{geometric}--\ref{comparison} we use the near orthogonality of the centers and the distance between them to show that there cannot be as many nearly equal sums as required by Step 2.
\end{enumerate}
To state the cancellation estimate in Step~1, put
\[
 T(z):=(\Re z)^{n/2}\bigl(\Theta_{\mathcal P}(z)-1\bigr)
\]
and define $z(s):=a(s)-ib(s)$, where
\[
 b(s):=\tanh(\pi s/4),\qquad a(s):=2b(s)/s,\qquad a(0):=\pi/2.
\]
Normalize the radius of the balls to be \[R:=\sqrt n/(2\pi)\] (so the $n$th root of the volume of one ball tends to $\sigma$, the asymptotic base of the Cohn--Elkies bound). The minimum distance between centers is then at least $2R=\sqrt n/\pi$; the number of centers per unit volume is
\[
 \rho:=\frac{N}{\vol(\R^n/\Lambda)},
\]
and the packing density is $\rho v_nR^n$. Write $\lambda := n/2$. 

\begin{proposition}\label{cancel}
Let $\mathcal P$ be a periodic set in $\R^n$ with minimum distance at least $\sqrt n/\pi$. Then $T(a)\le e^{o(n)}$ locally uniformly for $a>0$. For each sufficiently large fixed $s_0$ there are $c_0,\delta>0$ and $n_0$, depending only on $s_0$, such that for $n\ge n_0$,
\begin{equation}\label{phase}
 |T(z)|\le e^{-c_0 n}\qquad (|z-z(s_0)|<\delta).
\end{equation}
Both estimates are uniform in $\mathcal P$.
\end{proposition}

\noindent \textbf{AI disclosure.} This proof was developed with large language models. The author is, by and large, pretty irresponsible.

\section{Proof of Theorem \ref{main}}\label{analytic}
As in the Cohn--Elkies argument, we seek a real radial Schwartz function $F\colon\mathbb R^n\to\mathbb R$ whose sum over pairs of centers gives an upper bound on the packing density. Our aim is to prove $\rho\le e^{-cn}$ for some $c>0$ uniformly in the packing. We assume Proposition~\ref{cancel} and fix one $s_0$ for which \eqref{phase} holds.  

\begin{itemize}
\item In \S1.1 we average the sum of $F(x-y)$ over pairs of centers $x,y$ as we dilate the packing. Poisson summation expresses this average as a sum over the dual lattice.
\item In \S1.2 we construct $F$ as a weighted integral of Gaussians. In \S1.3 we use the cancellation in Proposition~\ref{cancel} to choose a perturbation of this weight.
\item In \S1.4 we show that the sum over pairs of centers is exponentially small for every dilation. In \S1.5 we show that the average over dilations is at least a constant times $\rho n^{-3/2}$.
\end{itemize}

\subsection{A criterion for bounding the density}

For a real radial Schwartz function $F$ on $\R^n$ and a fixed $q>1$, put
\[
 B_F(h):=\frac{q^n}{N}\sum_{j=1}^N\sum_{y\in\mathcal P}
 F\bigl(qe^h(x_j-y)\bigr),\qquad h\ge0.
\]
For radial $F$, we write $F(r)$ for its value at any point of norm $r$.

\begin{lemma}\label{averaging}
If $\int_0^r t^n\widehat F(t)\dd t\ge0$ for every $r>0$, then
\[
 \frac{\rho}{n+1}\widehat F(0)\le\int_0^\infty B_F(h)e^{-h}\dd h.
\]
\end{lemma}

\begin{proof}
Poisson summation and the substitution $u:=e^{-h}$ give
\[
 \int_0^\infty B_F(h)e^{-h}\dd h
 =\rho\sum_{\xi\in\Lambda^*}
   \left|\frac1N\sum_{j=1}^N e^{2\pi i\ang{x_j,\xi}}\right|^2
   \int_0^1 u^n\widehat F(u\xi/q)\dd u.
\]
For $\xi\ne0$ the last integral equals
\[
 \left(\frac q{|\xi|}\right)^{n+1}
 \int_0^{|\xi|/q}t^n\widehat F(t)\dd t\ge0.
\]
Replacing $\widehat F$ by $|\widehat F|$ gives a bound of $O(|\xi|^{-n-1})$. Discarding everything besides $\xi=0$ proves the lemma.
\end{proof}

Thus, it suffices to construct $F$ and $q>1$ such that, for some $\eta>0$ and all sufficiently large $n$,
\begin{align}
 |B_F(h)|&\le e^{-\eta n}\qquad(h\ge0),\label{phys}\\
 \widehat F(0)&\gg n^{-1/2},\qquad
       \int_0^r t^n\widehat F(t)\dd t\ge0\qquad(r>0).\label{dual}
\end{align}

\subsection{Construction of the auxiliary function}
To bring the theta series into \eqref{phys}, we integrate Gaussians along the curve $z(s)$ of Proposition~\ref{cancel}. We take $F:=F_P$, where
\[
 F_P(x):=\int_\R e^{\lambda(H(s)+P(s))-\pi z(s)|x|^2}\dd s.
\]
We choose $H$ to account for the factor $z^{-\lambda}$ in the Fourier transform of the Gaussian.

Fourier transformation replaces $z$ by $1/z$, and on the curve that corresponds to passing from one boundary of the strip $-2\le\Im w\le0$ to the other. Extend $b$ and $z$ to complex arguments and write $w^*:=-w-2i$ and $f^*(w):=f(w^*)$. Then
\[
 r(w):=\frac{w}{2b(w)},\qquad z(w)=\frac{1-iw/2}{r(w)},\qquad z(w^*)=1/z(w).
\]
The singularities of $z$ at $0,-2i$ are removable. We have $\Re z>0$ on both boundaries and $\Re z(s-iy)\sim2/|s|$ uniformly in $0\le y\le2$ as $|s|\to\infty$. Thus $\Re z>0$ throughout the strip by the maximum principle applied to $-\Re z$. Define $H$ by $H'=rz'$ and $H(0)=\log(\pi/2)$. Differentiating and using $rz=1-iw/2$ gives
\[
 H^*=H-\log z,\qquad \Re H(s)=\log a(s)\quad(s\in\R),
\]
with constants determined at $-i$ and $0$, respectively.

Suppose $P$ is holomorphic on a slightly larger strip, with $P(-\bar w)=\overline{P(w)}$ and $P(w)=-\eta_0 w^2+i\beta w+O(1)$ there for some $\eta_0>0$, $\beta\in\R$. The symmetry makes $F_P$ real. Since $\Re z(s)\asymp (1+|s|)^{-1}$, Gaussian decay in $s$ gives $F_P\in\mathcal S(\R^n)$. Fourier transformation, a shift to the other boundary of the strip and the substitution $w\mapsto w^*$ give
\[
 \widehat F_P(\xi)=\int_{\R-2i}
 e^{\lambda(H(w)+P(w)-\log z(w))-\pi|\xi|^2/z(w)}\dd w
 = F_{P^*}(\xi).
\]

\subsection{The perturbation}
Take $P:=\tau Q$ and $q:=e^{\tau/4}$, where $\tau>0$ is small. Replacing $F(x)$ by $q^nF(qx)$ moves every nonzero distance between centers strictly beyond $2R$ while preserving the Fourier transform at zero. Put $\ell:=qe^h$. Separating the pairs with $x_j=y$ in the definition of $B_F(h)$ gives
\[
 B_F(h)=q^nF_P(0)+q^n\int_\R e^{\lambda(H(s)+\tau Q(s))}
 \bigl(\Theta_{\mathcal P}(\ell^2z(s))-1\bigr)\dd s.
\]
Since $\Re H(s)=\log a(s)$, the absolute value of the integrand, including the factor $q^n$, is
\begin{equation}\label{weightedtheta}
 e^{\lambda(\tau\Re Q(s)-2h)}|T(\ell^2z(s))|.
\end{equation}

Let $I$ be the union of two small closed intervals about $\pm s_0$ whose images under $z$ lie in the disk in \eqref{phase} and its conjugate. For small $h$ and $\tau$, the exponential decay of $T(\ell^2z(s))$ on $I$ allows $\Re Q$ to be positive there. We require $\Re Q(s)<0$ elsewhere for $s\ne0$.

On the other boundary, decay of $\Re Q^*$ controls the diagonal term and the Fourier integral, since $\widehat F_P=F_{P^*}$. We choose $(Q^*)'(0)=-i$ to obtain positivity of $\widehat F_P$ up to $2R\sqrt{1+2\tau}$.

\begin{lemma}\label{boundary}
There is a function $Q$ satisfying the holomorphy and symmetry conditions on $P$ above, with $Q(w)=-\alpha w^2+i\beta w+O(1)$ for some $\alpha>1$ and $\beta\in\R$, such that
\[
 \begin{gathered}
 Q(0)=Q'(0)=0,\qquad Q^*(0)=-1,\qquad (Q^*)'(0)=-i,\\
 \Re Q(s)\le -s^2/2\quad(s\in\R\setminus I),\qquad
 \frac d{ds}\Re Q^*(s)\le-2s\quad(s>0).
 \end{gathered}
\]
\end{lemma}

\begin{proof}
Put $\kappa:=\pi/4$, $p:=b(s_0)^2>1/5$ and $\alpha:=(3+p)/(4(1-p))>1$. For small $\delta_0>0$ take
\[
 \Psi(w):=\frac{i b(w)}{\kappa(1-b(w)^2/p+i\delta_0 b(w))},
 \qquad Q(w):=\frac{2}{1-p}\big(\Psi(w)-iw\big)-\alpha w^2 .
\]
Both poles in the $b$-plane lie above the real axis, whereas $b$ maps the strip into the closed lower half-plane. At $-2i$ the singularity of $\Psi$ is removable. The function $Q$ has the required reflection symmetry and quadratic growth. Since $b(w^*)=-1/b(w)$, we have $\Psi(w)=iw+O(w^2)$ and $\Psi^*(w)=ipw+O(w^2)$ at zero. This gives the four prescribed values.

For $t:=b(s)$ with $s$ real,
\[
 \Re\Psi(s)=\frac{\delta_0 t^2/\kappa}{(1-t^2/p)^2+\delta_0^2t^2},
 \qquad
 \Re\Psi^*(s)=\frac{\delta_0 t^2/\kappa}{(t^2-1/p)^2+\delta_0^2t^2}.
\]
The first is $O(\delta_0 s^2)$ outside the two intervals because $t^2=p$ only at $s=\pm s_0$. The second has derivative $O(\delta_0 |s|)$ everywhere since $1/p>1$. As $\alpha>1$, both inequalities follow for sufficiently small $\delta_0$.
\end{proof}

\subsection{The sum over pairs of centers}
Fix $Q$ as in Lemma~\ref{boundary}. We prove \eqref{phys}, beginning with the diagonal term $q^nF_P(0)$. By symmetry and integration, $\Re Q^*(s)\le-1-s^2$ on $\R$. Shift the contour to $\Im w=-2$, where
\[
 \Re H(s-2i)=-\tfrac12\log(1+s^2/4),\qquad
 \Re P(s-2i)\le-\tau(1+s^2).
\]
Since $q^n=e^{\lambda\tau/2}$, the diagonal is $O_\tau(e^{-\tau n/4})$.

For the remaining pairs we estimate \eqref{weightedtheta}. By the triangle inequality, $|T(\ell^2z(s))|\le T(\ell^2a(s))$. This is at most $e^{o(n)}$ on compact sets of $(s,h)$ by Proposition~\ref{cancel}, and at most $e^{O(n)}$ globally by the volume estimate in the proof of Lemma~\ref{realtheta}. Thus the quadratic decay of $\Re Q(s)$ and the term $-2h$ control the tails.

For $s\in I$, choose $h_0>0$ and then $\tau>0$ small enough that $\ell^2 z(s)$ stays in the two disks for $0\le h\le h_0$. Take $\tau\sup_{s\in\R}\Re Q(s)<\min(c_0,h_0)$. For $h\le h_0$ exponential decay follows from \eqref{phase} and conjugation, and for $h\ge h_0$ it follows from the term $-2h$.

Outside $I$, we have $\Re Q(s)\le-s^2/2$, so only a neighborhood of zero remains. Here we use $q>1$. For a pair $x_j\ne y$ put $X:=\ell^2|x_j-y|^2/(4R^2)\ge q^2$. The exponent in $F_P(\ell(x_j-y))$ divided by $\lambda$ is $H+P-(2X/\pi)z$. Since $P'(0)=0$,
\[
 \left.\frac{\partial}{\partial v}\Re\bigl(H+P-(2X/\pi)z\bigr)(iv)\right|_{v=0}
       =\frac{1-X}{2}\le\frac{1-q^2}{2}<0 .
\]
On a small rectangle about zero the derivative stays uniformly negative. Indeed $\Re(iz')>0$ there, so the derivative is largest for the smallest $X$. Shift a short segment centered at zero upwards by a fixed amount within the rectangle. Each term decreases by an exponential factor. On the original segment the sum of absolute values, including the normalization, is
\[
             e^{\lambda(\tau\Re Q(s)-2h)}T(\ell^2a(s)).
\]
It is at most $e^{o(n)}$ uniformly in $h$ by the same compact and tail bounds. At the two endpoints it is exponentially small since $\Re Q<0$, which also controls the vertical sides. This proves \eqref{phys}.

\subsection{The Fourier transform}
To prove \eqref{dual} we show that $F_{P^*}$ is positive up to a radius slightly larger than $2R$ and that the integral on this interval dominates the tail. For radius $t$, put $X:=\bigl(t/(2R)\bigr)^2$ and $X_0:=1+2\tau$. Write
\[
 \phi_X(w):=H(w)+P^*(w)-\frac{2X}{\pi}z(w),\qquad
 \psi_X(y):=\phi_X(-iy),\qquad F_{P^*}(t)=\int_\R e^{\lambda\phi_X(s)}\dd s.
\]
The function $\psi_X$ is real by reflection symmetry.

\begin{lemma}\label{saddle}
For $0\le X\le X_0$ the function $\psi_X$ has a unique stationary point $y_X\in[0,2]$. Uniformly on this range, for fixed small $\tau>0$,
\[
 F_{P^*}(t)=
 \left(\frac{2\pi}{\lambda\psi_X''(y_X)}\right)^{1/2}
 e^{\lambda\psi_X(y_X)}(1+o(1)),\qquad \psi_X''(y_X)\ge\tau .
\]
In particular $F_{P^*}(0)\gg_\tau n^{-1/2}$.
\end{lemma}

\begin{proof}

We claim that
\[
 h_X(s,y):=-\partial_s\Re\phi_X(s-iy)\ge\tau s
 \quad(s\ge0,\ 0\le y\le2).
\]
On the upper boundary put $\kappa:=\pi/4$ and write $u(s):=2a(s)/\pi=\int_0^1\operatorname{sech}^2(\kappa st)\dd t$. Then $0<u\le1$ and $0\le-u'\le2\kappa^2s/3=\pi^2s/24$. By Lemma~\ref{boundary},
\[
 h_X(s,0)\ge (1/u-X)(-u')+2\tau s
 \ge (2-\pi^2/12)\tau s .
\]
On the lower boundary put $A(s):=\Re z(s-2i)=2s\coth(\kappa s)/(s^2+4)$. For $x>0$, differentiation shows that $x\coth x$ is increasing and at most $1+x^2/3$. Thus
\[
 A\le2/\pi,\qquad A'\ge-2sA/(s^2+4).
\]
Using $\Re H(s-2i)=-\tfrac12\log(1+s^2/4)$ and the formula for $Q$ in Lemma~\ref{boundary}, which gives $\frac d{ds}\Re Q(s)=-2\alpha s+O(\min(s,1))$ for $s\ge0$, we obtain
\[
 h_X(s,2)\ge (1-8X/\pi^2)\frac{s}{s^2+4}
       +\tau\big(2\alpha s+O(\min(s,1))\big).
\]
Here $1-8X/\pi^2\ge1-8X_0/\pi^2$ stays positive. For large $s$ the linear term dominates the error. On bounded intervals the first term suffices for small $\tau$. Since $h_X(0,y)=0$ and $h_X(s,y)=2\alpha\tau s+O(1)$ uniformly as $s\to\infty$, the maximum principle for the harmonic function $\tau s-h_X$ proves the claim.

By harmonicity $\psi_X''(y)=\partial_s h_X(0,y)\ge\tau$, and direct substitution gives
\[
 \psi_X'(0)=(X-X_0)/2\le0,\qquad \psi_X'(2)=2X/\pi^2\ge0.
\]
Thus $y_X$ exists and is unique. On shifting to $\Im w=-y_X$ we have
\[
 \Re\phi_X(s-iy_X)\le\psi_X(y_X)-\tau s^2/2
\]
by integration and symmetry. Taylor expansion with $s=v/\sqrt\lambda$ now gives the stated asymptotic, uniformly by compactness and the Gaussian majorant $e^{-\tau v^2/2}$. At $X=0$ we have $y_0=2$ and $\psi_0(2)=H(-2i)+P(0)=0$.
\end{proof}

\begin{proof}[Completion of the proof of Theorem~\ref{main}]
By Lemma~\ref{saddle}, $F_{P^*}(t)>0$ for $0\le t\le 2R\sqrt{X_0}$ and the first estimate in \eqref{dual} holds. To prove the second, write $t=2R\sqrt X$ and put
\[
 U(X):=(2eX/\pi)^\lambda F_{P^*}(2R\sqrt X).
\]
Since $t^n\dd t$ is proportional to $X^\lambda\dd X/\sqrt X$, it suffices to prove
\[
 \int_0^{X_0}U(X)\frac{\dd X}{\sqrt X}>
 \int_{X_0}^\infty |U(X)|\frac{\dd X}{\sqrt X}.
\]

Write $g(v):=\log v-v+1$ and $L:=g(X_0)-\tau$. With $u:=u(s)=2a(s)/\pi$, the real contour bounds $|U(X)|$ for $X\ge X_0$ by the integral in $s$ of
\[
 e^{\lambda(g(Xu)-\tau-\tau s^2)}
 \le e^{\lambda(L-\delta s^2-2\tau(X-X_0)u/X_0)},\qquad
 \delta:=\tau(1-\pi^2/24)>0.
\]
The inequality follows from the tangent line to $g$ at $X_0$ and $1-u(s)\le\pi^2s^2/48$. Integrating first in $X$ and using $1/u\ll1+|s|$ gives an upper bound $O_\tau(e^{\lambda L})$ for the tail.

On the other hand, for $X$ just below $X_0$, Lemma~\ref{saddle} gives
\[
 \lambda^{-1}\log U(X)=f(X)+o(1),\qquad f(X):=\log(2eX/\pi)+\psi_X(y_X).
\]
Since $\psi_X'(y_X)=0$, differentiating gives $f'(X)=1/X-2z(-iy_X)/\pi$. At $X=X_0$ we have $y_X=0$, $f(X_0)=L$ and $f'(X_0)=1/X_0-1<0$. Thus $U(X)\ge e^{\lambda(L+\eta')}$ on a fixed interval to the left for some $\eta'>0$. Its contribution exceeds the tail for large $n$. This proves \eqref{dual}.

Together, \eqref{phys} and \eqref{dual} give $\rho\le e^{-cn}$ for some $c>0$ by Lemma~\ref{averaging}. Taking the supremum over periodic packings gives
\[
 \limsup_{n\to\infty}\Delta_n^{1/n}
 \le e^{-c}\lim_{n\to\infty}R\,v_n^{1/n}
 =e^{-c}\sigma<\sigma
\]
by Stirling's formula. Since $\CE_n^{1/n}\to\sigma$, we also have $\Delta_n\le e^{-cn/2}\CE_n$ for all sufficiently large $n$.
\end{proof}

\section{Proof of Proposition \ref{cancel}}\label{geom}
We first prove the real-axis estimate in Proposition~\ref{cancel},
\[
 T(a)=a^{n/2}\bigl(\Theta_{\mathcal P}(a)-1\bigr)\le e^{o(n)},
\]
uniformly over the packings and for $a$ in compact subintervals of $(0,\infty)$. We then prove the cancellation estimate \eqref{phase} by contradiction.

\begin{itemize}
\item In \S\S\ref{codes}--\ref{neighbors} we count pairs of centers to determine which distances contribute appreciably to $T(a)$.
\item In \S\S\ref{selection}--\ref{signed} we show that if \eqref{phase} fails, we can find centers near a common sphere for which many signed sums are close to one another. We quantify this by a lower bound for the Gaussian energy of the sums.
\item In \S\ref{geometric} we use the separation of the centers and the near orthogonality of the summands to bound the same energy from above. In \S\ref{comparison} we show that the two bounds are incompatible.
\end{itemize}

\subsection{Pairs of points on spheres}\label{codes}
For the real-axis estimate we count pairs of points on a common sphere. In \S\ref{geometric} the two projected summands may lie on spheres of different radii, so we also need a bound in that case.

\begin{lemma}\label{pairs}
Let $\mathcal X,\mathcal Y\subset\R^n$ be finite sets with minimum distance at least $1-o(1)$ within each set. Write $t(x,y):=\ang{x,y}/(|x||y|)$.

\smallskip\noindent
\textup{(i)} Suppose all points have norm $L+o(1)$ for fixed sufficiently large $L$. Put $s:=1-1/(2L^2)$. For $0\le c\le s$,
\[
 \#\{(x,y)\in\mathcal X\times\mathcal Y:|t(x,y)|\ge c\}
 \le\sqrt{|\mathcal X||\mathcal Y|}\left(2\sigma L\sqrt{1-c^2}\right)^n
       \exp\{O(nL^2e^{-8L^2})+o(n)\}.
\]

\noindent
\textup{(ii)} Suppose the norms on the two sets are $A+o(1)$ and $B+o(1)$ respectively, with $B\ge A$ fixed and $A$ sufficiently large. Put $r:=A/B$. For fixed $t$ with $|t|/r<1-1/(2A^2)$ and any $\epsilon_n\to0$, the number of pairs with $|t(x,y)-t|\le\epsilon_n$ is at most
\[
 \left(4\sigma^2AB\sqrt{1-t^2}\right)^n
 \exp\{O(nA^2 e^{-8A^2})+o(n)\}.
\]
\end{lemma}

\begin{proof}
\emph{The kernel for equal radii.} We first prove \textup{(i)} for radius $L$ and minimum separation at least one. We may assume that $n$ is even by adjoining one zero coordinate if needed. Divide the points by $L$ to put them on the unit sphere.

We shall bound a weighted sum over pairs, then average over orthogonal transformations to obtain the count. For the weight we use a nonnegative function $B$ of the inner product, normalized to have spherical mean one. The two kernels
\[
 B(t),\qquad (t-s-\gamma)B(t),\qquad t:=\ang{x,y},
\]
are positive definite for some $\gamma>0$ with $\gamma^{-1}=e^{o(n)}$, and
\[
 \frac1n\log B(1)\le\log(2\sigma L)+O(L^2e^{-8L^2})+o(1).
\]
Let $F_S(s)$ denote the spherical rate in \cite[(1.2)]{S}. The measure in \cite[Lemma~5.11]{S} has correlation $s$ and cost $F_S(s)$. As in the proof of \cite[Lemma~5.9]{S}, we mix in a small mass at a point of higher correlation and then approximate by a finite atomic measure. For each integer $j\ge1$ we can thus achieve correlation strictly greater than $s$ at cost at most $F_S(s)+1/(2j)$. By the construction in \cite[proof of Thm.~5.4]{S}, there are $0<\gamma_j<1$ and $n_j$ such that for every $n\ge n_j$ the resulting projections $P_x$ of rank $r_0$ in dimension $m$ satisfy
\[
 \theta\ge s+\gamma_j,\qquad \frac1n\log(m/r_0)\le F_S(s)+1/j,
\]
where $\theta$ is the largest eigenvalue of the transition matrix. Choose the $n_j$ strictly increasing and large enough that $\log(1/\gamma_j)\le n_j/j$. For $n_j\le n<n_{j+1}$ use the $j$th construction and put $\gamma:=\gamma_j$. Then $\gamma^{-1}=e^{o(n)}$ and $\frac1n\log(m/r_0)\le F_S(s)+o(1)$.

Normalize $\operatorname{tr}(P_xP_y)$ by its spherical mean to obtain $B(t)$. The trace kernel is positive definite, and \cite[Ch.~2, (53)]{O} gives positive definiteness of $(t-\theta)B(t)$. Adding $(\theta-s-\gamma)B(t)$ gives the second kernel.

By Cauchy--Schwarz,
\[
 \operatorname{tr}\big((\E P_x)^2\big)\ge r_0^2/m,
 \qquad B(1)=r_0/\operatorname{tr}\big((\E P_x)^2\big)\le m/r_0 .
\]

Write $\mathcal K,\mathcal E$ for the complete elliptic integrals of the first and second kinds at modulus $k$, with primes for the complementary modulus. Put $h:=1-k^2$ and $\ell:=\log(4/\sqrt h)$. In \cite[(1.2)]{S} the modulus is determined by $s=(\mathcal K-\mathcal E)/(k\mathcal K)$, and the excess of the exponent over $\log(2\sigma L)$ is
\[
 \tfrac12\log(\mathcal E+(k-1)\mathcal K)-\tfrac14\log k+
 \tfrac{\mathcal K}{2\pi}\big((2-h)\mathcal K'-2\mathcal E'\big).
\]
The expansions in \cite[\S\S19.5, 19.12]{D} give $\mathcal K=\ell+O(h\ell)$, $\mathcal E+(k-1)\mathcal K=1-h/4+O(h^2\ell)$ and $(2-h)\mathcal K'-2\mathcal E'=O(h^2)$. The terms linear in $h$ cancel. Since $2L^2=\ell+O(h\ell)$, the excess is $O(h^2\ell)=O(L^2 e^{-8L^2})$.

\emph{Counting pairs at equal radii.} On distinct points of either code we have $t\le s$. Summing the second kernel over $\mathcal X^2$ gives
\[
 \gamma\sum_{x,x'\in\mathcal X} B(\ang{x,x'})
 \le (1-s)|\mathcal X| B(1).
\]
The same holds for $\mathcal Y$. By Cauchy--Schwarz for the first kernel, every orthogonal transformation $U$ satisfies
\[
 \sum_{x\in\mathcal X,y\in\mathcal Y}B(\ang{x,Uy})
 \le\frac{1-s}{\gamma}\sqrt{|\mathcal X||\mathcal Y|}\, B(1).
\]

We average over orthogonal transformations $U$ for which $\ang{y,Uy}$ is uniformly distributed on $[-1,1]$ for every unit vector $y$.

Let $J_0$ be a fixed orthogonal complex structure on $\R^n$. Take $V$ Haar-distributed on $O(n)$ and $p$ uniform on $[-1,1]$, independently. Put
\[
 J:=VJ_0V^{-1},\qquad U:=pI+\sqrt{1-p^2}J.
\]
Then $Jy$ is uniform on the unit sphere of $y^\perp$. Thus $v:=Uy$ has density with respect to normalized surface measure
\[
 \frac1{2c_n}F(\ang{y,v}),\qquad F(t):=(1-t^2)^{-(n-3)/2},
\]
where $c_n/F(t)$ is the coordinate density and $c_n\asymp\sqrt n$.

For fixed unit vectors $x,y$, put $t:=\ang{x,y}$. The spherical average of $F(\ang{y,v})$ over $\ang{x,v}=u$ is at least
\[
                         F(\min\{|u|,|t|\})
\]
for almost every $u$. Indeed this average is symmetric in $|u|,|t|$ since $\ang{y,v}=tu+\sqrt{(1-t^2)(1-u^2)}Z$ for a coordinate $Z$ on $S^{n-2}$. We may take $u>|t|$. The cap $\ang{x,v}\ge u$ then contains neither pole $\pm y$, and on it
\[
 \Delta_{S^{n-1}} F(\ang{y,v})=(n-3) F(\ang{y,v})\ge0.
\]
Hence the boundary mean is at least the central value $F(t)$, by the mean value inequality.

Now let $u$ have probability density $B(u)c_n/F(u)$ on $[-1,1]$. Integrating the positive definite kernel $(u-s-\gamma)B(u)$ over the sphere gives $\E u\ge s+\gamma$. Since $u\le1$, we have $\Pr(u\ge s)\ge\gamma/(1-s)$. For $|t|\ge c$ the preceding mean value inequality therefore gives
\[
 \E_U B(\ang{x,Uy})
 \ge \frac1{2c_n}\E_u F(\min\{|u|,|t|\})
 \ge \frac{\gamma F(c)}{2c_n(1-s)} .
\]
Comparison with the upper bound proves \textup{(i)} for exact radii and separation. Radial projection, rescaling and continuity allow $o(1)$ changes in these parameters and in the angular threshold.

\emph{Unequal radii.} We reduce \textup{(ii)} to \textup{(i)} by taking parallel slices of equal radius through the two spheres. Choose a uniform unit vector $e$. Retain the points of the two codes whose projections on $e$ are within $1/n$ of $0$ and $B\sqrt{1-r^2}$, respectively. On projecting to $e^\perp$, both radii become $A+o(1)$, the separations remain at least $1-o(1)$ and the cosine becomes $t/r+o(1)$.

Applying \textup{(i)} with identical codes and $c=0$ first bounds the size of each projected code. A second application to the two codes together bounds the number of retained pairs by
\[
 (4\sigma^2A^2\sqrt{1-t^2/r^2})^n\exp\{O(nA^2e^{-8A^2})+o(n)\}.
\]

For a fixed pair, choose orthonormal coordinates in its plane so the two directions are $(1,0)$ and $(t,\sqrt{1-t^2})+o(1)$. The pair is retained exactly when the corresponding coordinates of $e$ lie in a parallelogram of area $\asymp n^{-2}$ centered at
\[
 \left(0,\sqrt{\frac{1-r^2}{1-t^2}}\right)+o(1).
\]
Their density at $(u,v)$ is $\frac{n-2}{2\pi}(1-u^2-v^2)^{(n-4)/2}$ on the unit disk. Thus the probability of retaining the pair is $((r^2-t^2)/(1-t^2))^{n/2}e^{o(n)}$. This estimate is uniform over the pairs. Dividing the bound on the expected count by the retention probability gives the claim, since
\[
 A^2\sqrt{1-t^2/r^2}\sqrt{\frac{1-t^2}{r^2-t^2}}=AB\sqrt{1-t^2}.
\]
\end{proof}

\subsection{The real-axis estimate}\label{neighbors}
We count nearby pairs by averaging the estimate of Lemma~\ref{pairs}\textup{(i)} over translates of a thin spherical shell.

\begin{lemma}\label{realtheta}
Let $A(r)$ be the mean number of other centers within distance $2Rr$ of a center, averaged modulo $\Lambda$. For each fixed $r>1$ and compact $I\subset(0,\infty)$,
\begin{equation}\label{real}
 A(r)\le(2\sigma r)^n e^{o(n)},\qquad \sup_{a\in I}T(a)\le e^{o(n)}.
\end{equation}
\end{lemma}

\begin{proof}
\emph{The neighbor count.} Measure distances in units of the diameter $2R$. Fix $L>r$ large and let
\[
 S:=\{x:L-1/n\le |x|\le L\},\qquad c:=1-\frac{r^2}{2L^2}.
\]
Average over translations $w+S$ with $w$ in a fundamental domain for $(2R)^{-1}\Lambda$. If two centers in the same translate are at distance at most $r$, the inner product of their directions from $w$ is at least $c-o(1)$. Apply Lemma~\ref{pairs}\textup{(i)} with both codes equal to the centers in the translate, expressed relative to $w$.

Integration counts each center with weight $\vol(S)$ and each ordered pair with difference $v$ with weight $\vol(S\cap(S+v))$, in both cases modulo periods. Uniformly for $1\le |v|\le r$,
\[
 \frac{\vol(S\cap(S+v))}{\vol(S)}
 \ge \left(1-\frac{r^2}{4L^2}\right)^{n/2}e^{o(n)} .
\]
Indeed, in a slab of width $c_L/n$ about the perpendicular bisector, the intersection contains in each cross section an annulus of width $\gg_L 1/n$ and radius $\sqrt{L^2-|v|^2/4}+O_L(1/n)$, for sufficiently small $c_L>0$. Dividing the integrated estimate by the contribution of single centers gives
\[
 \limsup_{n\to\infty}\frac{\log A(r)}n
 \le \log(2\sigma L)+\frac12\log\frac{1-c^2}{1-r^2/(4L^2)}+O(L^2e^{-8L^2})
 =\log(2\sigma r)+O(L^2e^{-8L^2}).
\]
Let $L\to\infty$.

\emph{The Gaussian sum.} A pair at distance $2Rr$ contributes $e^{-nar^2/\pi}$ to the sum before normalization. To combine this weight with the upper bound for $A(r)$, observe that
\[
 \max_{r>0} 2\sigma r e^{-ar^2/\pi}=a^{-1/2},
 \qquad r_{\mathrm{max}}=\sqrt{\pi/(2a)} .
\]
Indeed, on $r_1\le r\le r_2$ with $1\le r_1<r_2$, the contribution to $T(a)$ is at most
\[
 a^{n/2} A(r_2)e^{-nar_1^2/\pi}
 \le \bigl(2\sigma r_2\sqrt a\,e^{-ar_1^2/\pi}\bigr)^n e^{o(n)}.
\]
Subdivide a bounded range into intervals and let the mesh tend to zero after taking the limit superior of the $n$th roots. The maximum above bounds this limit superior by $1$, uniformly for $a\in I$. The same argument gives exponential decay outside any fixed neighborhood of $r_{\mathrm{max}}$.

For the tail, the elementary volume bound $A(r)\le(1+2r)^n$ and $A(r)=0$ for $r<1$ give $A(r)\le(3r)^n$ for all $r>0$. By partial summation, the contribution from $r>D$ is at most
\[
 \frac{2n}{\pi}\int_{\sqrt a\,D}^{\infty} u\bigl(3u e^{-u^2/\pi}\bigr)^n\dd u,
 \qquad u:=\sqrt a\,r.
\]
This is exponentially small for $D$ sufficiently large, uniformly for $a\in I$. Taking $D=0$ also gives $T(a)\le e^{O(n)}$ uniformly for all $a>0$.
\end{proof}

\subsection{Selecting centers near a sphere}\label{selection}
We now turn to the second assertion of Proposition~\ref{cancel}. Suppose that \eqref{phase} fails for arbitrarily large $s_0$, and fix one such $s_0$. Write $a:=a(s_0)$ and $b:=b(s_0)$. Letting the radius $\delta$ and the exponent $c_0$ in \eqref{phase} tend to zero gives a sequence of dimensions $n\to\infty$, periodic packings and complex numbers satisfying
\[
 z_n:=a_n-it_n\longrightarrow a-ib,\qquad |T(z_n)|\ge e^{-o(n)}.
\]
By the proof of Lemma~\ref{realtheta}, pairs with $|x-y|/(2R)$ outside any fixed neighborhood of $\sqrt{\pi/(2a)}$ contribute exponentially little. Put
\[
 L:=\sqrt{\pi/(4a)},\qquad \text{so that}\qquad \sqrt{\pi/(2a)}=\sqrt2 L.
\]
We shall find a point $w$ such that cancellation still fails among centers at distance approximately $2RL$ from $w$. In units of $2R$, the triangle with vertices $w,x,y$ then has sides close to $L,L,\sqrt2 L$ for the pairs of interest. Thus $x-w$ and $y-w$ are nearly orthogonal.

\emph{Averaging over the point $w$.}
For $w$ in a fundamental domain for $\Lambda$ and $x\in\mathcal P$ put
\[
 p_w(x):=(2a_n)^\lambda e^{-2\pi a_n|x-w|^2},\qquad \dd\mu(w):=\dd w/N .
\]
Summing over all centers and unfolding the integral in $w$ at the first center gives
\[
 \int\sum_x p_w(x)\dd\mu(w)=1,\qquad
 \int\sum_{x,y}p_w(x)p_w(y)e^{i\pi t_n|x-y|^2}\dd\mu(w)=a_n^\lambda\Theta_{\mathcal P}(z_n).
\]
Since $a<1$, the second integral equals $T(z_n)+a_n^\lambda$ with exponentially small diagonal term. Its modulus is therefore at least $e^{-o(n)}$. If we omit the phase, the integral is at most $e^{o(n)}$ by \eqref{real}.

\emph{Concentration of the three distances.}
Up to an exponentially small error, the mass of this last integral lies in any fixed neighborhood of
\[
             \frac{|x-w|}{2R}=\frac{|y-w|}{2R}=L,\qquad \frac{|x-y|}{2R}=\sqrt2 L .
\]
Indeed, writing $Z:=w-(x+y)/2$ gives the factorization
\[
 p_w(x)p_w(y)=a_n^\lambda e^{-\pi a_n|x-y|^2}
                  (4a_n)^\lambda e^{-4\pi a_n|Z|^2}.
\]
The first factor gives the concentration at $\sqrt2 L$ noted above.

After unfolding, the second factor is the conditional density of $Z$ given $x-y$. Thus $8\pi a_n|Z|^2$ has the $\chi_n^2$ distribution, and $|Z|/(2R)$ concentrates exponentially at $L/\sqrt2$. The component of $Z$ along $x-y$ is a Gaussian of bounded variance when $x\ne y$. The other two assertions now follow by writing $x-w=-Z+(x-y)/2$ and $y-w=-Z-(x-y)/2$.

\emph{Choosing $w$.}
Fix $\delta_1>0$. For each $w$ let
\[
 S_w:=\left\{x\in\mathcal P:\left|\frac{|x-w|}{2R}-L\right|<\delta_1\right\},
 \qquad M:=\sum_{x\in S_w}p_w(x).
\]
When $M>0$, draw $x,y$ independently from $S_w$ with probabilities $p_w(x)/M$ and put $X:=x-w$, $Y:=y-w$. Write
\[
 C:=\big|\E e^{i\pi t_n|X-Y|^2}\big|,\qquad
 p_{\mathrm{exc}}:=\Pr\left(\left||X-Y|/(2R)-\sqrt2 L\right|\ge\delta_1\right).
\]
Set $C:=0$ and $p_{\mathrm{exc}}:=0$ when $M=0$. The concentration estimates above show that $\int M^2p_{\mathrm{exc}}\dd\mu$ is exponentially small. Restricting the two sums to $S_w$ and applying the triangle inequality to the integral with the phase gives
\[
 \int M\dd\mu\le1,\qquad \int M^2\dd\mu\le e^{o(n)},\qquad \int M^2 C\dd\mu\ge e^{-o(n)} .
\]
We need a single $w$ for which $M$ and $C$ are large and $p_{\mathrm{exc}}$ is small. Choose $\gamma>0$ with $\int M^2p_{\mathrm{exc}}\dd\mu\le e^{-\gamma n}$. The function $M+M^2+e^{\gamma n}M^2p_{\mathrm{exc}}$ has integral at most $e^{o(n)}$. Hence for some $w$,
\[
 M^2 C\ge e^{-o(n)}\big(M+M^2+e^{\gamma n} M^2p_{\mathrm{exc}}\big)>0.
\]
Since $C\le1$, we obtain $M,C\ge e^{-o(n)}$ and $p_{\mathrm{exc}}\le e^{-\gamma n+o(n)}$.

We shall take signed sums of $k$ centers, where $k$ is an even integer satisfying
\[
 e^{2L^2}\le k\le 2e^{2L^2}.
\]
We keep $L$ and $k$ fixed as $n\to\infty$. For each fixed $\delta_1$ the estimates above give $p_{\mathrm{exc}}=o(C^{k^2})$. We may therefore let $\delta_1$ tend to zero sufficiently slowly with $n$.

Translate the packing so that the chosen $w$ is the origin. We have obtained independent, identically distributed centers $X,Y$ with
\[
 \frac{|X|}{2R}=L+o(1),\qquad
 C=\big|\E e^{i\pi t_n|X-Y|^2}\big|\ge e^{-o(n)},\qquad
 p_{\mathrm{exc}}=o(C^{k^2}).
\]
The first estimate holds on the entire support of $X$. Since $M\ge e^{-o(n)}$, the probability of any one center satisfies
\[
 \max_v\Pr(X=v)\le (2a_n)^\lambda e^{-n/2+o(n)}=(2\sigma L)^{-n}e^{o(n)}.
\]

\subsection{Phase cancellation and Gaussian energy}\label{signed}
Applying Jensen's inequality twice, we pass from the phase average $C$ to an exponential sum involving inner products of signed sums.

\emph{Signed sums.}
Let $X_1,\ldots,X_k$ be independent copies of $X$, and let $V$ be an independent copy of
\[
 U:=X_1+\cdots+X_{k/2}-X_{k/2+1}-\cdots-X_k.
\]
For $f(X,Y):=e^{i\pi t_n|X-Y|^2}$, Jensen's inequality gives
\[
 C^k\le \E_X|\E_Y f(X,Y)|^k
     \le \E_V|\E_X e^{2\pi i t_n\ang{X,V}}|.
\]
For the second inequality, expand the $k$th power using $k/2$ factors and $k/2$ conjugate factors, with independent samples $Y_j$. In
\[
 |X-Y_j|^2=|X|^2+|Y_j|^2-2\ang{X,Y_j},
\]
the terms $|X|^2$ cancel and the terms $|Y_j|^2$ give a phase independent of $X$. Taking the absolute value after averaging in $X$ removes this phase. Applying Jensen's inequality again and expanding in $X$ gives (cf.~\cite[p.~65]{GL})
\[
 C^{k^2}\le \E_V|\E_X e^{2\pi i t_n\ang{X,V}}|^k
          =\E e^{2\pi i t_n\ang{U,V}}.
\]

\emph{Restricting to nearly orthogonal summands.}
Discard a tuple if any two of its entries satisfy
\[
 \left|\frac{|X_i-X_j|}{2R}-\sqrt2 L\right|\ge\delta_1.
\]
By the union bound the change in the expectation above is at most $2k^2p_{\mathrm{exc}}=o(C^{k^2})$. Let $\nu$ be the law of $U$ restricted to the retained tuples, without renormalizing. Since we restrict the two tuples separately, their signed sums have joint measure $\nu\otimes\nu$.

For any two entries $X_i,X_j$ with $i\ne j$ in a retained tuple,
\[
 \frac{\ang{X_i,X_j}}{(2R)^2}
 =\frac{|X_i|^2+|X_j|^2-|X_i-X_j|^2}{2(2R)^2}
 =\tfrac12(L^2+L^2-2L^2)+o(1)=o(1).
\]
Since $k$ is fixed, it follows that
\[
                |U|^2=4kL^2R^2+o(n)\qquad (U\in\operatorname{supp}\nu).
\]

\emph{The Gaussian energy.}
Put $u:=a/k$, $t:=t_n$ and $\omega:=(t^2+u^2)/(2u)$. Define the Gaussian energy by
\[
 \mathcal E:=\iint e^{-\pi \omega|U-U'|^2}\dd\nu(U)\dd\nu(U').
\]

\begin{lemma}\label{energy-lower}
For the measure $\nu$ constructed above,
\begin{equation}\label{energy}
 \frac1n\log\mathcal E
 \ge -\log(2\sigma L\sqrt k)-\frac12\log\left(t+\frac{u^2}{t}\right)-o(1).
\end{equation}
\end{lemma}

\begin{proof}
By the bound $C^{k^2}\ge e^{-o(n)}$ and the estimate for the discarded tuples,
\[
 \left|\iint e^{2\pi it\ang{U,V}}\dd\nu(U)\dd\nu(V)\right|\ge e^{-o(n)}.
\]
To bound this integral from above in terms of $\mathcal E$, we replace each point $U$ by a Gaussian centered at $U$ and apply a rescaled Fourier transform. Put
\[
 g_U(\xi):=(4\omega)^{n/4}e^{-2\pi \omega|\xi-U|^2},\qquad
 Df(\xi):=h^{n/2}\widehat f(-h\xi),\qquad h:=2u\omega/t.
\]
Completing the square gives
\[
 \int g_U g_V=e^{-\pi \omega|U-V|^2},\qquad
 \int g_U\,Dg_V=(t/\omega)^\lambda
             e^{-\pi u(|U|^2+|V|^2)+2\pi it\ang{U,V}} .
\]
Set
\[
 G:=\int e^{\pi u|U|^2}g_U\dd\nu(U).
\]
Since $D$ is the Fourier transform followed by a unitary change of scale and a reflection, Plancherel's theorem and Cauchy--Schwarz give
\[
 \left|\int G\,DG\right|\le \|G\|_2^2.
\]
On the left, the weights in $G$ cancel the factors $e^{-\pi u(|U|^2+|V|^2)}$. On the right each weight is $e^{n/4+o(n)}$, since $u=a/k$ and $aL^2=\pi/4$. Thus
\[
 \left(\frac{t}{\omega}\right)^\lambda
 \left|\iint e^{2\pi it\ang{U,V}}\dd\nu(U)\dd\nu(V)\right|
 \le e^{n/2+o(n)}\mathcal E,
\]
and consequently
\[
 \frac1n\log\mathcal E\ge\frac12\log\frac{t}{e\omega}-o(1).
\]
Since $(2\sigma L\sqrt k)^2=e/(2u)$ and $2u\omega=t^2+u^2$, this is \eqref{energy}.
\end{proof}

\subsection{Counting nearly equal signed sums}\label{geometric}
We bound the Gaussian energy by counting the representations of signed sums near a fixed target.

\begin{lemma}\label{counting}
For the same measure $\nu$,
\begin{equation}\label{upper}
 \frac1n\log\mathcal E\le -\log(2\sigma L\sqrt k)
 +O\left(L^2e^{-16L^2/3}+kL^2e^{-32L^2/5}\right)+o(1).
\end{equation}
The $O$-constant is absolute, and $o(1)$ tends to zero for fixed $L,k$.
\end{lemma}

\begin{proof}
Since $\nu$ has mass at most one, it suffices to bound
\[
 \int e^{-\pi\omega|U-U'|^2}\dd\nu(U)
\]
uniformly in $U'\in\operatorname{supp}\nu$. We count tuples with their original weights, so distinct representations of a sum are counted separately.

\emph{Fixing the inner products.}
Measure distances in units of $2R$ and put
\[
  W:=\frac{U'}{2R},\qquad \frac{U}{2R}=\sum_{i=1}^k x_i,\qquad
 E:=W-\sum_{i=1}^k x_i,\qquad \beta:=|E|.
\]
Each $x_i$ includes its prescribed sign. Its possible values belong to a translate or a reflection of the rescaled packing, so they are separated by at least one. The Gaussian weight is $e^{-n\omega\beta^2/\pi}$. Since $\omega\asymp kL^2$, the part with $\beta>L^{-2}$ contributes at most $e^{-n\omega/(\pi L^4)}$, negligible in \eqref{upper}.

For $\beta\le L^{-2}$, group the tuples according to the Gram matrix of $W,x_1,\ldots,x_k$, recording each entry to within $1/n$. There are $n^{O_k(1)}=e^{o(n)}$ classes, so it suffices to bound the contribution of the largest class.

Choose a subsequence realizing the limit superior of the $n$th root of this contribution. Passing to a further subsequence, we may assume that the Gram matrices converge. In what follows we use the limiting inner products. By the near orthogonality proved in \S\ref{signed},
\[
 \ang{x_i,x_j}=L^2\delta_{ij},\qquad |W|^2=kL^2.
\]
Put $d_i:=\ang{x_i,E}$. Since $|W|=|\sum_i x_i|$ and $W=\sum_i x_i+E$,
\[
 2\sum_i d_i+\beta^2=0.
\]
We may therefore order the summands so that $d_k\le0$.

\emph{Choosing the first $k-3$ summands.}
Suppose $x_1,\ldots,x_{i-1}$ have been chosen and $j:=k-i+1$ summands remain. Let $W'$ be the projection of $W$ onto the orthogonal complement of the preceding summands. Then
\[
 |W'|=L\sqrt j+O(\beta),\qquad \ang{x_i,W'}=L^2+d_i .
\]
Indeed, the projection removes the preceding summands from $\sum_m x_m$ and leaves a projection of $E$ of norm at most $\beta$.

Let $G$ be the Gram matrix of $W,x_1,\ldots,x_{i-1}$. Its limit is nonsingular since the preceding summands are orthogonal in the limit and $|W'|>0$. For any remaining summand $x$, let $v(x)$ be the column of its inner products with these spanning vectors. The coefficients of its projection onto their span are $G^{-1}v(x)$.

For each position in the tuple, the entries of $G$ and $v(x)$ vary by $O(1/n)$ within the class. Since $G^{-1}$ is uniformly bounded, so do the projection coefficients. Hence for fixed preceding summands, possible values of $x_i$ project onto the orthogonal complement with separation at least $1-o(1)$. The limiting squared radius is
\[
 L_i^2:=L^2-\frac{(L^2+d_i)^2}{|W'|^2}=L^2(1-1/j)+O(1).
\]
For $j\ge4$ we apply Lemma~\ref{pairs}\textup{(i)} with both codes equal to the projected set and $c=0$. Thus the $n$th root of the number of choices at this step is at most
\[
 2\sigma L_i\exp\{O(L_i^2e^{-8L_i^2})+o(1)\}.
\]
For each $n$ we may apply the lemma to the preceding choices that maximize the number of possibilities for $x_i$, since every such sequence gives the same limiting radius and separation bound. This also applies to the pair count below, since the projected inner product $\ang{x,y}-v(x)^{\mathsf T}G^{-1}v(y)$ likewise has a common limit.

\emph{Choosing two summands together.}
Continuing one at a time would leave a squared radius $L^2/2+O(1)$ at $j=2$. The resulting error $O(L^2e^{-4L^2})$ is too large to compare with $1-b$.

Instead, when $j=3$, project $x_{k-2}$ and $x_{k-1}$ onto the same orthogonal complement. Denote their projected radii in increasing order by $A\le B$. Then $A^2,B^2=2L^2/3+O(1)$ and their projected cosine is
\[
 \cos\varphi=-\frac{(L^2+d_{k-2})(L^2+d_{k-1})}{|W'|^2 AB}
             =-\tfrac12+O(\beta/L).
\]
Since $A/B=1+O(L^{-2})$, Lemma~\ref{pairs}\textup{(ii)} bounds the $n$th root of the number of pairs by
\[
 4\sigma^2AB\sin\varphi\exp\{O(A^2e^{-8A^2})+o(1)\}.
\]
Once this pair is fixed, the final summand lies in a ball of radius $\beta+o(1)<1/2$ and is therefore unique.

\emph{The Gram determinant.}
Write $\vol$ for the volume of a parallelotope. Applying Gram--Schmidt in the order $W,x_1,\ldots,x_{k-1}$ gives
\[
 \left(\prod_{i=1}^{k-3}L_i\right)AB\sin\varphi
 =\frac{\vol(W,x_1,\ldots,x_{k-1})}{|W|}.
\]
The last two projected vectors span a parallelogram of area $AB\sin\varphi$. Subtracting $x_1,\ldots,x_{k-1}$ from $W$ replaces it by $x_k+E$ without changing the volume. Since $d_k\le0$,
\[
 |x_k+E|^2=L^2+2d_k+\beta^2\le L^2+\beta^2.
\]
Hadamard's inequality and $|W|=L\sqrt k$ now give
\[
 \frac{\vol(W,x_1,\ldots,x_{k-1})}{|W|}
 \le\frac{L^{k-1}}{\sqrt k}\frac{|x_k+E|}{L}
 \le\frac{L^{k-1}}{\sqrt k}\exp\left(\frac{\beta^2}{2L^2}\right).
\]
After taking $n$th roots, the Gaussian weight contributes $e^{-\omega\beta^2/\pi}$, which absorbs the last exponential factor since $\omega\asymp kL^2$.

\emph{Combining the estimates.}
By \S\ref{selection} each tuple has probability at most $(2\sigma L)^{-nk}e^{o(n)}$. Multiplying its $n$th root by the bounds for the number of choices gives the leading factor
\[
 (2\sigma L)^{-k}(2\sigma)^{k-1}\frac{L^{k-1}}{\sqrt k}=\frac1{2\sigma L\sqrt k}.
\]
The projected squared radii are $2L^2/3+O(1)$ at $j=3$, $3L^2/4+O(1)$ at $j=4$, and at least $4L^2/5-O(1)$ for $j\ge5$. Thus the total error in the logarithm of the $n$th root is
\[
 \underbrace{O\bigl(L^2e^{-16L^2/3}\bigr)}_{j=3,4}
 +\underbrace{O\bigl(kL^2e^{-32L^2/5}\bigr)}_{j\ge5}+o(1).
\]
This proves \eqref{upper}.
\end{proof}

\subsection{Comparison of the two bounds}\label{comparison}
\begin{proof}[Completion of the proof of Proposition~\ref{cancel}]
Cancel the common term $-\log(2\sigma L\sqrt k)$ in \eqref{energy} and \eqref{upper} and let $n\to\infty$ with $s_0$ and $k$ fixed. Since $t\to b$ and $u=a/k$, the inequality $\log x\le x-1$ gives
\[
 1-b\le\frac{a^2}{k^2b}
    +O\left(L^2e^{-16L^2/3}+kL^2e^{-32L^2/5}\right).
\]
Now let $s_0\to\infty$ through the values for which we assumed that \eqref{phase} fails. Then $L\to\infty$ and $b\to1$. The relation $b=\tanh(2L^2b)$ gives
\[
 1-b=(1+b)e^{-4L^2b}\ge e^{-4L^2}.
\]
Since $e^{2L^2}\le k\le 2e^{2L^2}$ and $a=\pi/(4L^2)$,
\[
 \frac{a^2}{k^2b}=O(L^{-4}e^{-4L^2}),\qquad
 L^2e^{-16L^2/3}+kL^2e^{-32L^2/5}=O(L^2e^{-22L^2/5}).
\]
Thus $1-b\le o(1-b)$, a contradiction. This proves \eqref{phase}.
\end{proof}

\end{document}